\RequirePackage{amsmath}
\newif\ifcameraready
\camerareadytrue
\documentclass[dvipsnames,runningheads]{llncs}
\usepackage[T1]{fontenc}
\usepackage[misc]{ifsym}
\usepackage{lmodern}
\usepackage{graphicx}
\usepackage{commands}
\usepackage[hidelinks]{hyperref}
\usepackage{color}
\begin{document}
\title{Data-Driven Connected Components on Homogeneous Spaces}
\ifcameraready
\author{
Nicky J. van den Berg\textsuperscript{\Letter,}\inst{1,}\inst{2} \&
Finn M. Sherry\inst{2} \and
R. Duits\inst{2}
}
\authorrunning{N.J. van den Berg \& F.M. Sherry, R. Duits}
\institute{
University Eye Clinic Maastricht, Maastricht UMC+, Maastricht, The Netherlands
\\
\email{\texttt{nicky.vandenberg@maastrichtuniversity.nl}}
\and
CASA \& EAISI, Dept. of Mathematics \& Computer Science, Eindhoven University of Technology, Eindhoven, the Netherlands
\\
\email{\texttt{\{n.j.v.d.berg,f.m.sherry,r.duits\}@tue.nl}}
}
\fi

\maketitle
\begin{abstract}
We develop a new algorithm to identify $\delta$-connected components in homogeneous spaces.
Elements belong to the same $\delta$-connected component if a chain joins them where each step has length at most $\delta$.
The new algorithm is \emph{data-driven}, e.g., movement along line structures is stimulated.
The presented algorithm relies on a single dilation of a morphological dilation PDE, enriched with a cost function to include the data term, which ensures the accuracy of the solution.
We prove that the algorithm finds all $\delta$-connected components in the lifted data.
Additionally, we theoretically motivate that previous data-driven Riemannian metric approximations are not accurate enough for our purposes.

In the experiments, we apply the data-driven $\delta$-connected components to fundus images.
These images require processing in the homogeneous space of positions and orientations, where crossing vessels are separated.
Including a data-driven cost function in the morphological dilation PDE improves the identification of vascular trees compared to a constant cost function, as the geodesic fronts are steered along the lifted blood vessels.


\keywords{Connected components \and Homogeneous spaces \and Multi-orientation processing \and Retinal fundus imaging}
\end{abstract}

\section{Introduction}\label{sec:introduction}

Fundus images are an easy and non-invasive way to capture the retinal vasculature.
These images can then be used to monitor several diseases, including diabetes and Alzheimer's disease \cite{weiler2015arteriole,colligris2018ocular}.
Clinical biomarkers such as tortuosity are calculated per vessel type (arteries/veins) and per vessel tree.
To calculate those biomarkers, connected artery-vein separated trees are required. As annotating them by hand is laborious, fully automatic identification of full vascular trees is needed.
This is challenging because vessel segmentations (or orientation scores) often give fragmented vascular structures with gaps from low contrast and crossings and bifurcations.
Grouping those pieces into the right trees is essential to automatically extract vascular features.

In the past, researchers have tried to group segments using topological data analysis and connected component methods \cite{Chazal2013persistenceBased,VanDeGronde2015PathBased,Berg2026Connected}.
In \cite{Berg2026Connected}, they developed a method that can deal with interrupted vascular structures and groups lines using perceptual grouping (closeness and alignment).
Elements are $\delta$-connected if a chain joins them in which each step has distance at most $\delta$ in position-orientation space $\M_2 \coloneqq \R^2\times S^1$.
They show that this method outperforms existing methods, but it does not use any information from the underlying image beyond the elements to be grouped.
This is undesirable because two fragments separated by a faint line structure should be connected, whereas the same fragments without the contextual information should not be connected.

Therefore, we develop a new \textit{data-driven} $\delta$-connected component algorithm that includes the underlying data to determine the components on lifted multi-orientation images \cite{Sherry2025OrientationCake}, defined on position-orientation space $\M_2$.
On this space, Pai et al. \cite{Pai2025EntropicGroup} proposed data-driven Riemannian metrics for a different purpose, namely effective data-driven optimal transport.
These approximations were accurate enough for the optimal transport approximation, but are not sufficiently accurate for our $\delta$-connected component application (Thm.~\ref{thm:K_lower_bound}).
Instead, we rely on the morphological dilation PDE enriched with a better multi-source initialization and a data-driven cost function forcing motion along the blood vessels. 
We solve it for a distance $\delta/2$ \textit{once} using finite differences, immediately identifying \textit{all} components in the lifted data (Thm.~\ref{thm:monotonicity_connected_components}).
The introduced algorithm requires far fewer iterations than the algorithm presented in \cite{Berg2026Connected}, because only one dilation step is sufficient to identify \textit{all} components in the lifted data.

In our experiments on optic disc-centered retinal images from the STAR dataset \cite{AbbasiSureshjani2015biologicallyInspired,Zhang2016robust}, we show that the newly proposed data-driven $\delta$-connected components outperform the invariant $\delta$-connected components (constant cost function):
fewer components overlap multiple vascular trees when using data-driven components compared to their invariant alternative when the total number of identified components is the same as the number of vascular trees in the image.

\subsubsection{Our Contributions.}
We develop a new algorithm to efficiently identify data-driven $\delta$-connected components.
This algorithm can handle data-driven distances by solving the morphological dilation PDE using finite differences.
It only requires \textit{one} dilation step, compared to existing methods requiring many steps.
It indeed finds all (data-driven) $\delta$-connected components, as we prove in Thm.~\ref{thm:monotonicity_connected_components}.
We also theoretically motivate (Thm.~\ref{thm:K_lower_bound}) that previous data-driven Riemannian metric approximation methods \cite{Pai2025EntropicGroup} are not accurate enough for our purposes.   

The experiments on optic disc-centered retinal images show that the data-driven $\delta$-connected components outperform the invariant $\delta$-connected components \cite{Berg2026Connected}, as fewer components overlap multiple vascular trees, when the total number of components is the same as the number of vascular trees in the image.
\section{Background}\label{sec:background}
We briefly discuss some background theory that is relevant to understanding data-driven $\delta$-connected components.
In Sec.~\ref{sec:distances_on_homogeneous_spaces}, we first describe Lie groups and homogeneous spaces, and then define data-driven metrics thereon.
Next, in Sec.~\ref{sec:multiorientation_processing}, we introduce position-orientation space $\M_2$, the space in which we perform our data-driven $\delta$-connected components experiments in Sec.~\ref{sec:experiments}.
\subsection{Distances on homogeneous spaces}\label{sec:distances_on_homogeneous_spaces}
A Lie group is a smooth manifold with a compatible group product. If $G$ is a Lie group, we denote the product of $g_0, g_1 \in G$ by $g_0 g_1$, and the inverse of $g \in G$ by $g^{-1}$.
Lie groups encode continuous symmetries, and can act on other spaces. If $G$ acts on smooth manifold $M$, we denote the action of $g \in G$ on $\p \in M$ by $g \p$. 
If this action is moreover transitive, i.e.\ for any $\p, \q \in M$ there exists a $g \in G$ such that $g \p = \q$, then we call $M$ a \emph{($G$-)homogeneous space}.
In the special case that $M \cong G$, we say that $M$ is the principal homogeneous space.

A smooth manifold may be equipped with a \emph{Riemannian metric tensor field} (metric for short) $\G \in \Gamma(T^*M \otimes T^*M)$.
When $M$ is a $G$-homogeneous space and $\G_{g \p}(gX, gY) = \G_\p(X, Y)$ for all $g \in G$, $\p \in M$, $X, Y \in T_\p M$, we call $\G$ an \emph{invariant metric}.
Homogeneous spaces equipped with (left) invariant metrics have nice properties, such as geodesic completeness.
In this work we also consider \emph{data-driven metrics}. For some \emph{cost function} $C: M \to [C_\mathrm{min}, \infty)$, where $C_\mathrm{min} > 0$, and invariant metric $\G$ the data-driven metric $\G^C$ is given by
\begin{equation}\label{eq:data-driven_metric}
\G_\p^C(X, Y) \coloneqq C^2(\p) \G_\p(X, Y) \textrm{ for } \p \in M, \textrm{ and } X, Y \in T_\p M.
\end{equation}
One has $\G = \G^1$, $d = d_1$, so that the invariant situation ($C=1$) is subsumed by the data-driven case.
Any metric $\G^C$ induces a distance $d_C: M \times M \to \R^+$ via 
\begin{equation}\label{eq:distance}
d_C(\p, \q) \coloneqq \inf_{\gamma \in \Gamma_\p^\q} \length_C(\gamma), \textrm{ with } \Gamma_\p^\q \coloneqq \{\gamma \in \PC^1([0, 1], M) \mid \gamma(0) = \p, \gamma(1) = \q\},
\end{equation}
for $\p, \q \in M$, where $\PC^1$ denotes the continuous functions that are piecewise once continuously differentiable, and where $\length_C$ is the length functional 
\begin{equation}\label{eq:length_functional}
\length_C(\gamma) \coloneqq \int_0^1 \sqrt{\G^C_{\gamma(t)}(\dot{\gamma}(t), \dot{\gamma}(t))} \diff t.
\end{equation}
From now on, we will write $\G$ and $\G^C$ for invariant and data-driven metrics, and $d$ and $d_C$ for invariant and data-driven distances, respectively.

The distance~\eqref{eq:distance} between a pair of points can be bounded by computing the length of a single curve connecting the pair.
On homogeneous spaces we have an easy, intrinsic way to find such a curve $\gamma$, using the Lie group exponential map:
\begin{definition}[Lie group exponential and logarithm]\label{def:lie_group_exp_log} \ \\
Let $G$ be a Lie group, with Lie algebra $\mathfrak{g}$. The \emph{exponential} map is defined by \cite[Prop.~20.5]{Lee2012SmoothManifolds}
\(\exp: \mathfrak{g} \to G; A \mapsto \gamma(1)\), with $\gamma$ the 1-parameter subgroup with $\dot{\gamma}(0) = A$.
There exist open $0 \in U \subset \mathfrak{g}$ and $e \in V \subset G$ such that $\exp: U \to V$ is a diffeomorphism \cite[Prop.~20.8f]{Lee2012SmoothManifolds}.
Given such a choice of $U$ and $V$, we define the \emph{logarithm} $\log: V \to U$ by $\log \after \exp = \id_U$, $\exp \after \log = \id_V$.
\end{definition}
When $\exp$ is surjective, any pair of points $\p, \q \in M$ can be connected by the ($\ul{p}$-projected) \emph{exponential curve} $\gamma(t) \coloneqq \exp(t \log(g(\p, \q))) \p$, 
where $g(\p, \q) \in G$ is a,
not necessarily unique,
group element such that $g(\p, \q) \p = \q$.
This motivates the definition of the \emph{logarithmic distance approximation} 
\begin{equation}\label{eq:logarithmic_distance_approximation}
\rho_C(\p, \q) \coloneqq \length_C(\gamma) \geq d_C(\p, \q), \textrm{ with } \gamma(t) = \exp(t\log(g(\p, \q))) \p.
\end{equation}
When \(M \not \cong G\), one must choose \(g: M \times M \to G\).
To ensure \(\rho_1\) is invariant, one must impose \(h g(\p, \q) h^{-1} = g(h \p, h \q)\) for all \(h \in G\). When \(M \cong G\), e.g.\ \(\M_2 \cong \SE(2)\), there is a unique choice with this symmetry.
One can show that
\begin{equation}\label{eq:invariant_logarithmic_distance_approximation}
\rho_C(\p, \q) = \|\log(g(\p, \q)) \p\| \int_0^1 C(\gamma(t)) \diff t,
\end{equation}
with $\|v\| \coloneqq \sqrt{\G_\p(v, v)}$ for all $\p \in M$, $v \in T_\p M$.
The logarithmic distance approximation has been extensively studied in the $\SE(2)$-invariant case, see e.g. \cite{Bellaard2023AnalysisPDEGCNNs}.
The logarithmic distance approximation can still be quite expensive to compute for non-trivial cost functions.
For this reason, Pai \& Bellaard et al. introduced a different approximation \cite{Pai2025EntropicGroup}:
\begin{equation}\label{eq:pai_single_approximation}
d_C(\p, \q) \approx \hat{d}_C(\p, \q) \coloneqq C(\p)\, d(\p, \q).
\end{equation}
In practice, the invariant distance is replaced by its logarithmic approximation:
\begin{equation}\label{eq:pai_double_approximation}
\hat{\rho}_C(\p, \q) \coloneqq C(\p)\,\rho_1(\p, \q) = C(\p) \|\log(g(\p, \q)) \p\|
\end{equation}
as a tractable distance approximation.

\subsection{Multi-orientation processing}\label{sec:multiorientation_processing}
While the ideas in this work apply more generally to Lie groups and their homogeneous spaces, for our application we restrict our attention:
\begin{definition}[Roto-translation group and position-orientation space]\label{def:roto-translation_position-orientation}
The special Euclidean group $\SE(2) \coloneqq \R^2 \rtimes \SO(2)$ is the Lie group of roto-translations with group product $(\vec{x}, R), (\vec{y}, S) \mapsto (\vec{x} + R \vec{y}, R S)$. Group
$\SE(2)$ acts on \emph{position-orientation space} $\M_2 \coloneqq \R^2 \times S^1$ with action
$(\vec{x}, R) (\vec{y}, \vec{n}) \coloneqq (\vec{x} + R \vec{y}, R \vec{n})$ for $(\vec{x}, R) \in \SE(2)$, $(\vec{y}, \vec{n}) \in \M_2$.
We parametrise $\M_2$ with $(\vec{x}, \vec{n}) \leftrightarrow (\vec{x}, \theta)$, where $\vec{n} = (\cos(\theta), \sin(\theta))$,
and write
$R_\theta \coloneqq \begin{pmatrix} \cos(\theta) & -\sin(\theta) \\ \sin(\theta) & \cos(\theta) \end{pmatrix}$.
\end{definition}
We define the \emph{$\SE(2)$-invariant frame} $\{\A_i\}_{i = 1}^3$ on $\M_2$ by
\[
\begin{aligned}
\A_1|_{(\vec{x}, \vec{n})} & \coloneqq \cos(\theta) \partial_x|_{(\vec{x}, \theta)} + \sin(\theta) \partial_y|_{(\vec{x}, \theta)}, \\
\A_2|_{(\vec{x}, \vec{n})} & \coloneqq -\sin(\theta) \partial_x|_{(\vec{x}, \theta)} + \cos(\theta) \partial_y|_{(\vec{x}, \theta)}, \\
\A_3|_{(\vec{x}, \vec{n})} & \coloneqq \partial_\theta|_{(\vec{x}, \theta)}. 
\end{aligned}
\]
$\SE(2)$-invariant metrics are precisely those that have constant components in the invariant frame, i.e. the metric $\G$ is $\SE(2)$-invariant if and only if there exist $g_{ij} \in \R$ for $i, j = 1, 2, 3$ such that for all $\p \in \M_2$ it holds that $\G_\p(\A_i, \A_j) = g_{ij}$.
We focus on metrics that are diagonal, since these have a transparent interpretation; following the notation in \cite{Bellaard2023AnalysisPDEGCNNs}, we then define $w_i > 0$ for $i, j = 1, 2, 3$ such that $\G_\p(\A_i, \A_j) = w_i^2 \delta_{ij}$.
If we interpret the length of a curve as the cost of a Reeds-Shepp-style car taking that path, then $w_1$ and $w_2$ define the cost of moving forward and sideways, respectively, and $w_3$ is the cost of turning \cite{Reeds1990OptimalBackwards}. 
In general, computing the distance~\eqref{eq:distance} exactly is difficult, even when $C \equiv 1$, so that often distance approximations such as \eqref{eq:logarithmic_distance_approximation} or \eqref{eq:pai_double_approximation} are used.

\begin{figure}[t]
\centering
\begin{tikzpicture}
\draw(0, 0)node[inner sep=0]{\includegraphics[width=\linewidth]{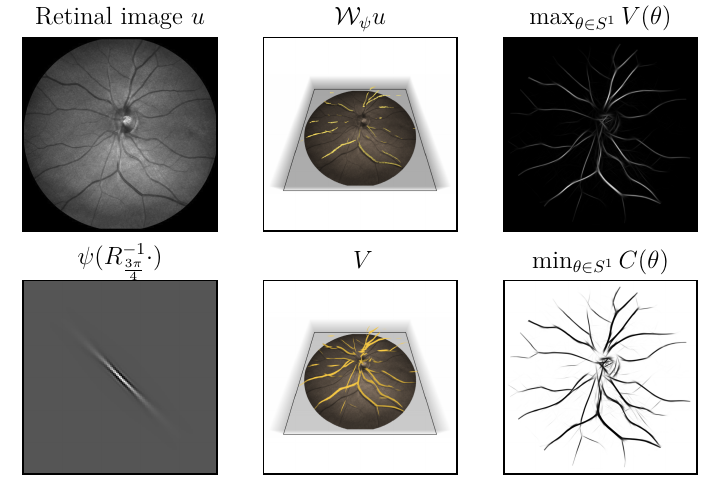}};
\draw[->,thick](-1.5,  0.7) -- ++(1,    0)    node[pos=1.15]{$x$};
\draw[->,thick](-1.5,  0.7) -- ++(0.25, 0.75) node[pos=1.15]{$y$};
\draw[->,thick](-1.5,  0.7) -- ++(0,    1)    node[pos=1.15]{$\theta$};
\draw[->,thick](-1.5, -3.4) -- ++(1,    0)    node[pos=1.15]{$x$};
\draw[->,thick](-1.5, -3.4) -- ++(0.25, 0.75) node[pos=1.15]{$y$};
\draw[->,thick](-1.5, -3.4) -- ++(0,    1)    node[pos=1.15]{$\theta$};
\end{tikzpicture}
\caption{Example of (from left to right) retinal image STAR 48, its vesselness \cite{Hannink2014CrossingVesselness}, and the corresponding cost function (Def.~\ref{def:cost_function}).}\label{fig:vesselness_example}
\end{figure}
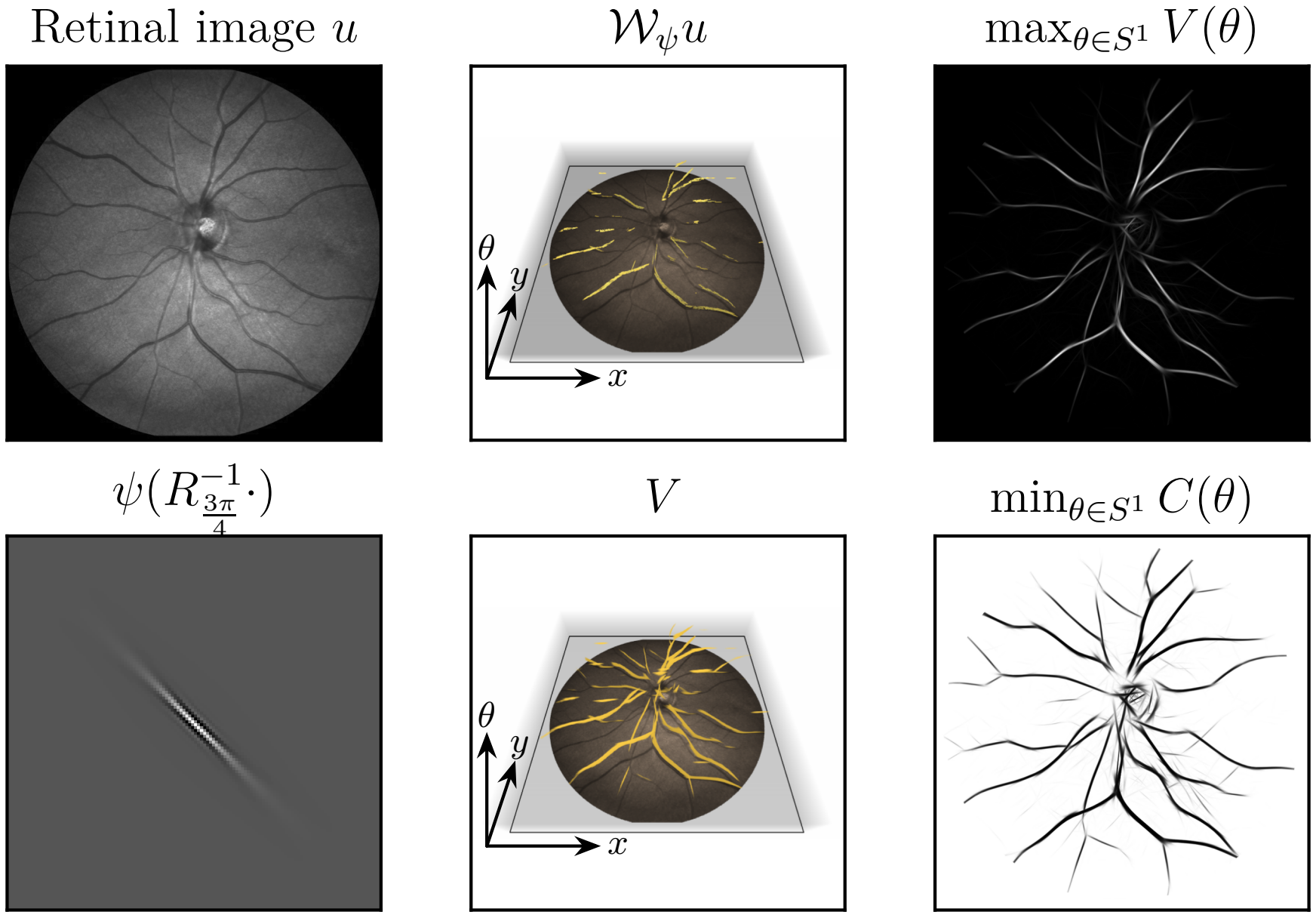

To get the benefits of multi-orientation processing 
we must \emph{lift} the data from $\R^2$ to $\M_2$.
For this, we use the \emph{invertible orientation score transform}.
\begin{definition}[Orientation score]\label{def:orientation_score}
Let $u \in \LL_2(\R^2)$. Then the \emph{orientation score} of $u$ is given by
\begin{equation}\label{eq:orientation_score}
\W_\psi u(\vec{x}, \theta) \coloneqq \int_{\R^2} \overline{\psi(R_\theta^{-1}(\vec{y} - \vec{x}))} u(\vec{y}) \diff \vec{y}
\end{equation}
where $\psi \in \LL_1(\R^2) \intersection \LL_2(\R^2)$ is a \emph{cakewavelet} (cf.~Fig.~\ref{fig:vesselness_example}).
\end{definition}
Cakewavelets are designed to pick up line-like features at all scales, and have been shown to be near optimal in terms of position-orientation uncertainty \cite{Sherry2025OrientationCake}.

We want to perform connected components on retinal images (see Fig.~\ref{fig:vesselness_example}). 
To segment the vessels in such an image, we use the following cost function:
\begin{definition}[Cost function]\label{def:cost_function}
For $\lambda, p > 0$, we define the \emph{cost function} as
\begin{equation}\label{eq:cost_function}
C(\p) \coloneqq (1 + \lambda V(\p)^p)^{-1},
\end{equation}
where $V: \M_2 \to [0, 1]$ is the \emph{vesselness}.
\end{definition}
As can be seen in Fig.~\ref{fig:vesselness_example}, the noise is reduced and the vessels are enhanced in the vesselness $V$ compared to the orientation score $\W_\psi u$.
We set the parameters $\lambda = 100$ and $p = 3$ to further enhance the vessels in the cost function.

\section{\texorpdfstring{$\delta$}{delta}-Connected components}\label{sec:connected_components}
In \cite{Berg2026Connected}, $\delta$-connected components on Lie groups was developed, with a practical focus on $\SE(2) \cong \M_2$.
In that work the metric was moreover always assumed to be invariant.
We extend the theory to general Riemannian manifolds,
which include homogeneous spaces with data-driven metrics.
Let $M$ be such a manifold, with distance $d$. 
The core idea is to divide some initial (compact) data $I \subset M$ into components.
Between any pair of points in a component, it must be possible to find a chain of points within that same component between this pair,
such that the pair-wise distances in the chain are bounded by some chosen radius $\delta$.
Additionally, if such a chain can be constructed for a pair of points, then they must belong to the same component.
To simplify notation, we assume that the data $I$ is a compact, non-empty subset of $M$, and denote the distance by $d$.
\begin{definition}[$\delta$-connectedness]\label{def:delta-connectedness}
Let $\delta > 0$.
Define 
equivalence relation $\sim$ by $\p \sim \q$ if and only if
there exist $m \in \N$ and $\{\pr_i\}_{i = 0}^m \subset I$, with $\pr_0 = \p$ and $\pr_m = \q$ such that $d(\pr_{i + 1}, \pr_i) \leq \delta$ for $i = 0, \ldots, m - 1$.
If $\p \sim \q$, we say that $\p$ and $\q$ are $\delta$-connected.
The set of $\delta$-connected components is then defined as $I^\delta \coloneqq I / \sim$.
\end{definition}
In \cite{Berg2026Connected}, van den Berg et al. proposed an algorithm
to find the $\delta$-connected components, which involves iteratively growing candidate components.
The growing of sets is formalised as follows:
\begin{definition}[$\delta$-thickened set]\label{def:delta-thickened_set}
Let $A \subset M$ compact and non-empty, and $\delta > 0$. 
Set $d(\p, A) \coloneqq \min_{\q \in A} d(\p, \q)$.
Define the $\delta$-thickened version of $A$ as
\begin{equation}\label{eq:delta-thickened_set}
A_\delta \coloneqq \{\p \in M \mid d(\p, A) \leq \delta\}.
\end{equation}
\end{definition}
Next we propose an alternative algorithm to find the $\delta$-connected components which greatly reduces the computational cost compared to the algorithm in \cite{Berg2026Connected}.
We essentially build on the fact that connectedness is a topological notion, and not a metrical/Riemannian notion per se.
\begin{theorem}[Connected components by a single dilation]\label{thm:monotonicity_connected_components}
Let $I \subset M$ be a compact subset in Riemannian manifold $(M, d)$.
 Let $I_{\delta/2}$ be defined by (\ref{eq:delta-thickened_set}).
Let $\delta > 0$. Write $(I_{\delta/2})^0$ for the (topological) connected components of $I_{\delta/2}$. Then, 
\begin{equation}\label{eq:monotonicity_connected_components}
I^\delta = (I_{\delta/2})^0 \intersection I \coloneqq \{C^0 \intersection I \mid C^0 \in (I_{\delta/2})^0\}.
\end{equation}
\end{theorem}
\begin{proof}
One has $(C^\delta)_{\delta/2} \intersection I = C^\delta$ for all $C^\delta \in I^\delta$,
so 
result~\eqref{eq:monotonicity_connected_components} is equivalent 
to
$(I^\delta)_{\delta/2} = (I_{\delta/2})^0$.
It hence suffices to show that $(I^\delta)_{\delta/2}$ is a connected components partition of $I_{\delta/2}$,
as such a partition is unique.
To show this, we take $C^\delta \in I^\delta$, and prove that (1) $(C^\delta)_{\delta/2}$ is connected, and 
(2) $(C^\delta)_{\delta/2} \union (D^\delta)_{\delta/2}$ is disconnected for each other $\delta$-connected component $D^\delta \in I^\delta \setminus C^\delta$.

(1) Connectedness and path-connectedness coincide as $M$ is a manifold \cite[Prop~4.26]{Lee2011TopologicalManifolds}. 
Hence, let $\p, \q \in (C^\delta)_{\delta/2}$, and
$\tilde{\p}, \tilde{\q} \in C^\delta$ such that $d(\p, \tilde{\p}), d(\q, \tilde{\q}) \leq \delta/2$.
There exist $m \in \N$, $\{\pr_i\}_{i = 0}^m$ such that $d(\pr_i, \pr_{i + 1}) \leq \delta$ and $\pr_0 = \tilde{\p}$, $\pr_m = \tilde{\q}$.
We see that $\pr_i$ and $\pr_{i + 1}$ are path-connected in $I_{\delta/2}$:
consider the minimising geodesic $\gamma: [0, 1] \to M$ from $\pr_i$ to $\pr_{i + 1}$,
which lies in $I_{\delta/2}$ as $d(\gamma(t), I) \leq \min\{d(\gamma(t), \pr_i), d(\gamma(t), \pr_{i + 1})\} \leq \delta/2$.
Similarly, $\tilde{\p}$ and $\tilde{\q}$ are connected to $\p$ and $\q$, respectively.
Hence $\p$ and $\q$ are path-connected, and so $(C^\delta)_{\delta/2}$ is connected.

(2) The set $(C^\delta)_{\delta/2} \union (D^\delta)_{\delta/2}$ is disconnected as $(C^\delta)_{\delta/2}$ and $(D^\delta)_{\delta/2}$ are non-empty and separated \cite[Lem.~23.1]{Munkres2000Topology}.
They are separated as they are (i) closed in $I_{\delta/2}$ and (ii) disjoint.
(i) $(C^\delta)_{\delta/2}$ and $(D^\delta)_{\delta/2}$ are closed since they are the dilation of the compact sets $C^\delta$ and $D^\delta$, respectively.
(ii) Suppose for contradiction that there exists a $\p \in (C^\delta)_{\delta/2} \intersection (D^\delta)_{\delta/2}$.
Then there exist $\p_C \in C^\delta$, $\p_D \in D^\delta$ such that $d(\p_C, \p), d(\p, \p_D) \leq \delta/2$.
It follows that $d(\p_C, \p_D) \leq \delta$, so that $\p_C \sim \p_D$, contradicting that $C^\delta$ and $D^\delta$ are distinct $\delta$-connected components.
\qed
\end{proof}

Thm.~\ref{thm:monotonicity_connected_components} proves the correctness of Alg.~\ref{alg:find_all_components_new},
since it shows that the $\delta/2$ dilated $\delta$-connected components of the original data $I$ are precisely the path-connected components of the $\delta/2$-dilated data $I_{\delta/2}$.
Alg.~\ref{alg:find_all_components_new} greatly reduces the number of 
thickening steps which need to be computed compared to the algorithm in \cite{Berg2026Connected}.

\begin{algorithm}[t]
\caption{\texttt{find\_all\_components}: Find the $\delta$-connected components in data $I$, w.r.t. metric $\G$, using an existing path-connected components algorithm.}\label{alg:find_all_components_new}
\begin{algorithmic}[1]
\Procedure{\texttt{find\_all\_components}}{$I$, $\delta$, $\G$} \Comment{Data ($I$), radius ($\delta$) w.r.t. metric $\G$}
\State $I^\delta \gets \emptyset$
\State $(I_{\delta/2})^0 \gets \texttt{path\_connected\_components}(I_{\delta/2})$
\For{$[\p] \in (I_{\delta/2})^0$} \Comment{Intersect components with data $I$}
    \State $I^\delta \gets I^\delta \union ([\p] \intersection I)$
\EndFor
\State \textbf{return} $I^\delta$
\EndProcedure
\end{algorithmic}
\end{algorithm}

\subsection{Distance approximation}\label{sec:distance_approximation}
Computing $\delta$-thickened sets requires access to the distance. One might hope to use a distance approximation such as \eqref{eq:pai_double_approximation}.
Indeed, for the implementation of the $\SE(2)$-invariant connected components algorithm in \cite{Berg2026Connected}, the logarithmic distance approximation was used. 
Pai \& Bellaard et al. \cite[Thm.~1]{Pai2025EntropicGroup} derived the following relative error bounds for approximation~\eqref{eq:pai_single_approximation} to justify their use of the related approximation~\eqref{eq:pai_double_approximation}:
\begin{proposition}[Data-driven distance approximation error bounds]\label{prop:previous_result}
Let $M$ be a manifold with metric $\G$. Let $f: M \to \R$ be $K$-Lipschitz w.r.t. $d$, i.e.\ $|f(\p) - f(\q)| \leq K d(\p, \q)$. Define $m = \max e^f/\min e^f \geq 1$ and $C = e^{2f}$. Then,
\begin{equation}\label{eq:previous_result}
e^{-K m d(\p, \q)} \leq d_C(\p, \q) / \hat{d}_{C}(\p, \q) \leq e^{K d(\p,\q)} \text{ for all } \p, \q \in M.
\end{equation}
\end{proposition}
We now argue that in the data-driven case this approximation is too crude for our application of grouping vessels in the homogeneous space of positions and orientations \(\M_2\), in spite of the error bounds in Prop.~\ref{prop:previous_result}.
Since the error bounds in Prop.~\ref{prop:previous_result} strongly depend on the Lipschitz constant, we study it more closely.

\begin{figure}[t]
\centering
\includegraphics[width=\linewidth]{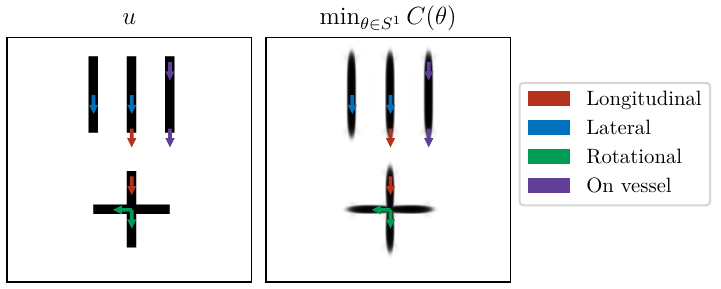}
\caption{Testing the performance of distance approximation~\eqref{eq:pai_double_approximation} for four pairs of position-orientations.
Left: image with (simplified) features common in retinal images.
Right: corresponding cost function~\eqref{eq:cost_function}.}\label{fig:distance_test_cases}
\end{figure}

We consider a typical cost function $C$ used for the processing of retinal images. 
Specifically, suppose the image contains vessels with radius $R_\mathrm{vessel}$.
The vesselness is then designed such that $V(\p) = 1$ if $\p \in \M_2$ is at the centre of a vessel, and $V(\q) = 0$ if $\q \in \M_2$ is not on the vessel.
We now choose $\p$ in the centre of a vessel, and define $\q = \exp(R_\mathrm{vessel} A_2) \p$, i.e.\ $\q$ is on the edge of the vessel, so that $V(\p) = 1$ and $V(\q) = 0$.
Let $C$ be the corresponding cost function as given in \eqref{eq:cost_function}.
We can then bound the Lipschitz constant as follows:
\begin{theorem}[Lipschitz constant lower bound]\label{thm:K_lower_bound}
With the aforementioned cost function \(C\) on \(\M_2\), inducing distance \(d_C\) according to \eqref{eq:distance}, the Lipschitz constant $K$ in Prop.~\ref{prop:previous_result}, \begin{equation}\label{eq:K_lower_bound}
K \geq \log(1 + \lambda)/\min\{w_2 R_\mathrm{vessel}, w_1 R_\mathrm{vessel} + w_3 \pi\}.
\end{equation}
\end{theorem}
\begin{proof}
It holds that 
\(K d(\p, \q) \geq \frac{1}{2} \left|\log(1 + \lambda |V(\q)|^p) -\log(1 + \lambda |V(\p)|^p)\right|\).
Using the logarithmic distance approximation~\eqref{eq:invariant_logarithmic_distance_approximation} we find that
\begin{equation}\label{eq:K_lower_bound_intermediate_result_1}
d(\p, \q) \leq \rho_1(\p, \q) = \|\log(\exp(R_\mathrm{vessel} A_2)) \p\| = w_2 R_\mathrm{vessel}.
\end{equation}
We then find using Prop.~\ref{prop:previous_result} and the definition of the cost function \eqref{eq:cost_function} that 
\begin{equation}\label{eq:K_lower_bound_1}
K \geq |f(\p) - f(\q)|/d(\p, \q) \geq \log(1 + \lambda)/(w_2 R_\mathrm{vessel}).
\end{equation}
This bound is sharp when the spatial anisotropy $\zeta = w_2/w_1$ is not too large \cite{Bellaard2023AnalysisPDEGCNNs}.
In the sub-Riemannian setting where $\zeta \to \infty$, the bound becomes trivial, however.
We then consider a different curve $\gamma$ to find an upper bound to the distance $d(\p, \q)$.
Let
$\gamma_1(t) \coloneqq (\vec{x}_\p, \theta - t \pi/2)$,
$\gamma_2(t) \coloneqq ((1 - t) \vec{x}_\p + t \vec{x}_\q, \theta - \pi/2)$, and
$\gamma_3(t) \coloneqq (\vec{x}_\q, \theta - (1 - t) \pi/2)$, where $\p = (\vec{x}_\p, \theta)$ and $\q = (\vec{x}_\q, \theta)$.
After reparametrisation,
we see that $\gamma_1 \union \gamma_2 \union \gamma_3 \eqqcolon \gamma \in \Gamma_\p^\q$ (recall \eqref{eq:distance}), so that
\begin{equation}\label{eq:K_lower_bound_intermediate_result_2}
d(\p, \q) \leq \length_1(\gamma) = \sum_{i = 1}^3 \length_1(\gamma_i) = w_3 \frac{\pi}{2} + w_1 R_\mathrm{vessel} + w_3 \frac{\pi}{2} = w_1 R_\mathrm{vessel} + w_3 \pi.
\end{equation}
We therefore find another lower bound to the Lipschitz constant:
\begin{equation}\label{eq:K_lower_bound_2}
K \geq |f(\p) - f(\q)|/d(\p, \q) \geq \log(1 + \lambda)/(w_1 R_\mathrm{vessel} + w_3 \pi).
\end{equation}
Combining the lower bounds \eqref{eq:K_lower_bound_1}~and~\eqref{eq:K_lower_bound_2} yields the result. \qed
\end{proof}
\ \\[0pt]
We also consider some practical numerical examples to assess the quality of the distance approximation.
We have constructed a ($256 \times 256$) test image $u$, with corresponding cost function $C$ (with $\lambda = 100$ and $256$ orientations), see Fig.~\ref{fig:distance_test_cases}, which contains simplified versions of structures that are commonly seen in retinal images.
The base metric $\G$ is highly anisotropic, with $w_1 = 0.03$, $w_2 = 0.3$, and $w_3 = 1$, as is desirable for this application. 
We then compute the exact distance $d_C$~\eqref{eq:distance} and the approximate distance $\hat{\rho}_C$~\eqref{eq:pai_double_approximation} between four different pairs of position-orientations:
\textcolor{BrickRed}{(Longitudinal)} they are aligned, bridging a gap between two structures;
\textcolor{RoyalBlue}{(Lateral)} they lie on two parallel structures;
\textcolor{ForestGreen}{(Rotational)} they share their position, but one lies on a vertical structure and the other on a horizontal structure;
\textcolor{RoyalPurple}{(On vessel)} they are aligned on a single structure.
The (approximate) distances in each situation are shown in Tab.~\ref{tab:distance_comparisons}, along with the ratio $\frac{d_C(\p_0, \p_1)}{\hat{\rho}_C(\p_0, \p_1)}$.
We see that the distance approximation greatly underestimates the exact distance in the \textcolor{BrickRed}{Longitudinal}, \textcolor{RoyalBlue}{Lateral}, and \textcolor{ForestGreen}{Rotational} cases, where the position-orientations are on different structures in the image.
Conversely, in the \textcolor{RoyalPurple}{On vessel} test case, where the position-orientations are on the same structure, the distance approximation actually overestimates the true distance.
Thus the distance approximation~\eqref{eq:pai_double_approximation} is not suitable for our $\delta$-connected components application, as it will tend to underestimate the distance between disconnected components and overestimate the distance within a connected component.
\begin{table}[b]
\centering
\caption{Distance $d_C$~\eqref{eq:distance}, distance approximation $\hat{\rho}_C$~\eqref{eq:pai_double_approximation}, and their ratio for four pairs of position-orientations.}\label{tab:distance_comparisons}
\begin{tabular}{r|c|c|c}
& $d_C(\p_0, \p_1)$ & $\hat{\rho}_C(\p_0, \p_1)$ & $\frac{d_C(\p_0, \p_1)}{\hat{\rho}_C(\p_0, \p_1)}$ \\ \hline
\textcolor{BrickRed}{Longitudinal}  & 1.003 & 0.094 & 10.67 \\ \hline
\textcolor{RoyalBlue}{Lateral}      & 2.667 & 0.131 & 20.28 \\ \hline
\textcolor{ForestGreen}{Rotational} & 1.529 & 0.099 & 15.50 \\ \hline
\textcolor{RoyalPurple}{On vessel}  & 0.036 & 0.108 & 0.329
\end{tabular}
\end{table}
We therefore need another way to compute $\delta$-thickened sets. 
Note that a set $A \subset \M_2$ may be represented by its indicator function $1_A$.
Then the indicator of the $\delta$-thickened set $A_\delta$ is precisely the morphological dilation by $\delta$ of $1_A$.
We can compute the morphological dilation by solving 
\begin{equation}\label{eq:morphological_dilation}
\begin{cases}
\partial_t U = +\| \grad_C U \|_C, & \textrm{ on } [0, \delta] \times \M_2, \\
U(0) = 1_A, & \textrm{ on } \M_2,
\end{cases}
\end{equation}
with $\|v\|_C \coloneqq \sqrt{\G_\p^C(v, v)}$ for all $\p \in \M_2$, $v \in T_\p \M_2$, and gradient
$\grad_C U(\p) \coloneqq C^{-2}(\p) \sum_{i = 1}^3 w_i^{-2}  \A_i|_\p U \A_i|_\p$.
It now holds that $1_{A_\delta} = U(\delta)$.

We solve the dilation PDE~\eqref{eq:morphological_dilation} using forward Euler time discretisation and a Rouy-Tourin style upwind scheme \cite{Rouy1992ViscosityShading,Bekkers2015PDESE2}, which is min-max stable for $\Delta t$ less than $\tau_S$ \cite[Thm.~16]{Sherry2026DiffusionSpace}:
{\small
$\tau_S^{-1} = \sqrt{\frac{w_1^{-2} + w_2^{-2}}{\Delta x} + \frac{w_3^{-2}}{\Delta \theta}} / C_\mathrm{min}$},
where $\Delta x=\Delta y$ and $\Delta \theta$ are the discretisation step sizes. 


\section{Experiments}\label{sec:experiments}
\begin{figure}
    \begin{subfigure}[t]{0.45\linewidth}
        \centering
        \hspace*{\fill}%
        \begin{tikzpicture}
            \begin{axis}[
                width=\linewidth, height=\linewidth,
                xmin=0, xmax=27.51,
                ymin=0, ymax=173,
                xlabel={$\delta$}, ylabel={Identified Components},
                legend cell align={left},
            ]
                \addplot[RoyalBlue, thick] table[ col sep=space, header=true, x=delta, y=CC]{Figures/Experiments/PersistencyPlots/STAR_48_OSN_DDCC_deltas_numCC.txt}; 
                \addlegendentry{Data-driven}
                
                \addplot[BrickRed, thick] table[ col sep=space, header=true, x=delta, y=CC]{Figures/Experiments/PersistencyPlots/STAR_48_OSN_CC_deltas_numCC.txt}; 
                \addlegendentry{Invariant}
                \addplot[gray,dashed, domain=0:30] {16};
            \end{axis}
        \end{tikzpicture}
    \end{subfigure}%
    \hspace*{\fill}%
    \begin{subfigure}[t]{0.45\linewidth}
        \centering
        \begin{tikzpicture}
            \begin{axis}[
                width=\linewidth, height=\linewidth,
                scatter/classes={a={mark=o, draw=black}},
                xmin=0, xmax=0.4,
                ymin=0, ymax=0.4,
                xlabel={Invariant},
                ylabel={Data-driven}
            ]
            
            \addplot[scatter, only marks, scatter src=explicit symbolic]
            table[x=CC, y=DDCC, meta=label] {
            CC DDCC label
            0.08648706 0.06596109 a
            0.11385949 0.12418717 a
            0.11448763 0.13879859 a
            0.18831345 0.20498915 a
            0.15616836 0.23033382 a
            0.06836578 0.05283308 a
            0.09312259718069205 0.2001993450092553 a
            0.2381967213114754 0.34672131147540985 a
            };
                \path[name path = A] (axis cs:0,0) -- (axis cs:3,3);
                \path[name path = B] (axis cs:3,0) -- (axis cs:3,3);
                \path[name path = C] (axis cs:0,0) -- (axis cs:0,3);
                \addplot[red, fill opacity=0.2] fill between [of=A and B];
                \addplot[green, fill opacity=0.2] fill between [of=A and C];
                \draw[dotted] (axis cs:0,0)--(axis cs:3,3);
                
            \end{axis}
        \end{tikzpicture}
    \end{subfigure}%
    \hspace*{\fill}%
    \caption{(left) The persistency plot of data-driven $\delta$-connected components (blue) and  invariant $\delta$-connected components (orange). The dashed gray line is the number of vessel trees in the ground truth. (right) The relative error as described in Eq. \eqref{eq:accuracy}. In the green area the data-driven $\delta$-connected components outperform the invariant $\delta$-connected components, and in the red area the reverse.}\label{fig:accuracies}
\end{figure}
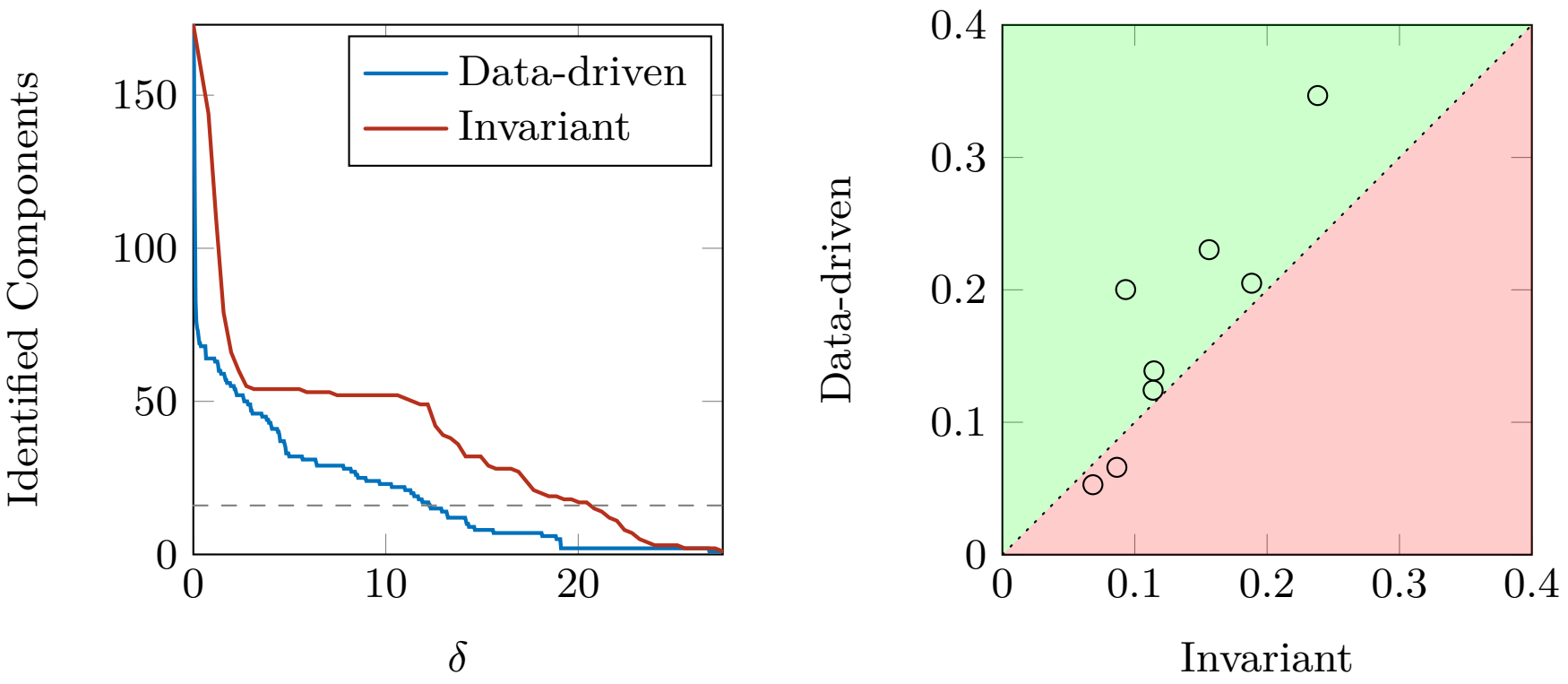

We calculate the $\delta$-connected components on a lift of a manual segmentation of the vasculature of eight optic disc centered images of the STAR dataset \cite{AbbasiSureshjani2015biologicallyInspired,Zhang2016robust}, using metric tensor weights $w \approx (0.05, 50, 5)$.
The experiments are available at 
\ifcameraready
\url{https://github.com/NickyvdBerg/DataDrivenConnectedComponents}.
\else
\textbf{anonymous}.
\fi
To enable a fair comparison of the performance of the invariant and data-driven $\delta$-connected component algorithms, we first calculate the number of components for various values of $\delta$, cf. Fig.~\ref{fig:accuracies} (left).
As we aim to identify all vascular trees in this image,
we choose $\delta$ such that the number of identified components is closest to, but at least, the number of vascular trees in the image.

\begin{figure}[t]
    \centering
    \hspace*{\fill}%
    \begin{subfigure}[t]{0.49\linewidth}
        \centering
        \includegraphics[width=0.8\linewidth]{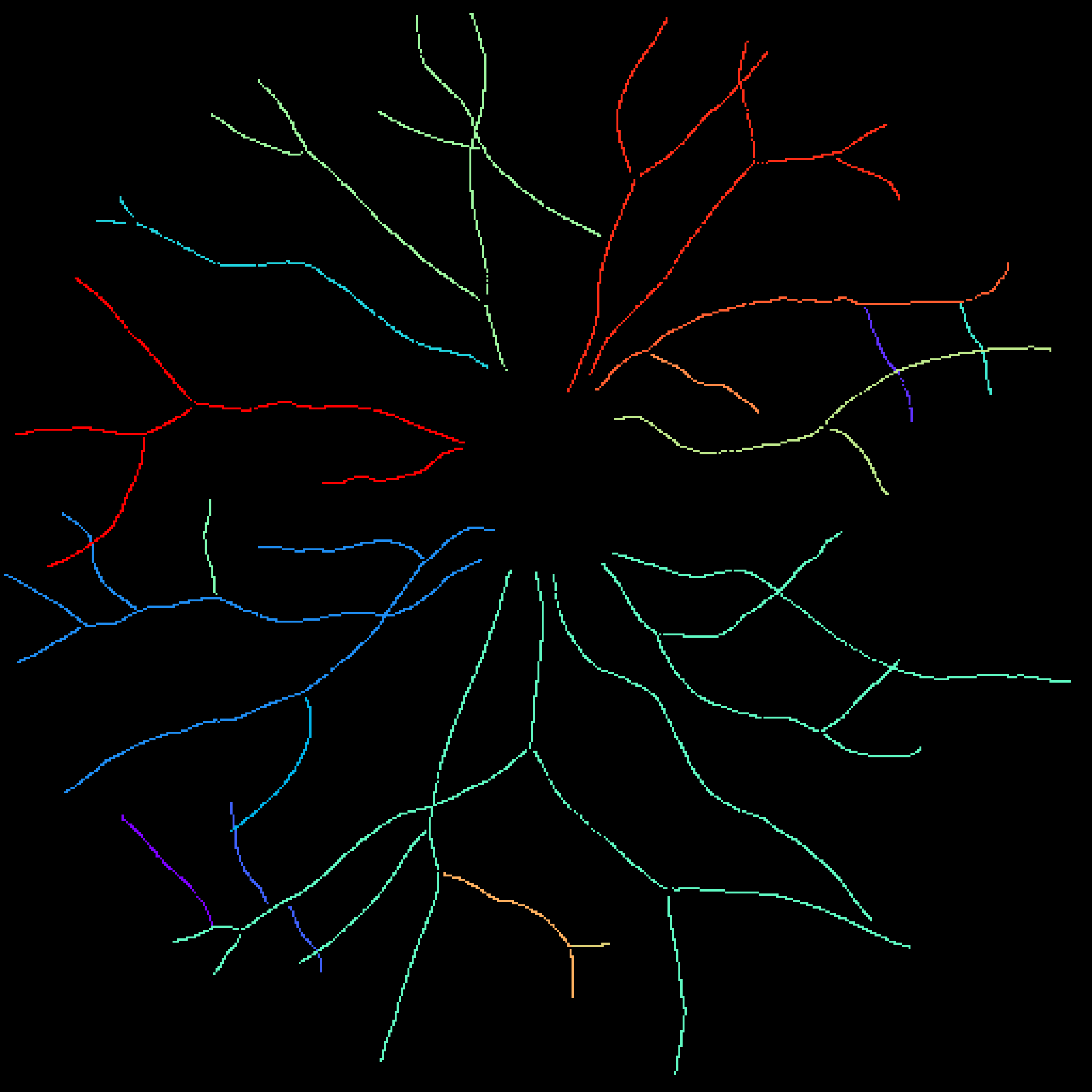}
    \end{subfigure}%
    \hspace*{\fill}%
    \begin{subfigure}[t]{0.49\linewidth}
        \includegraphics[width=0.8\linewidth]{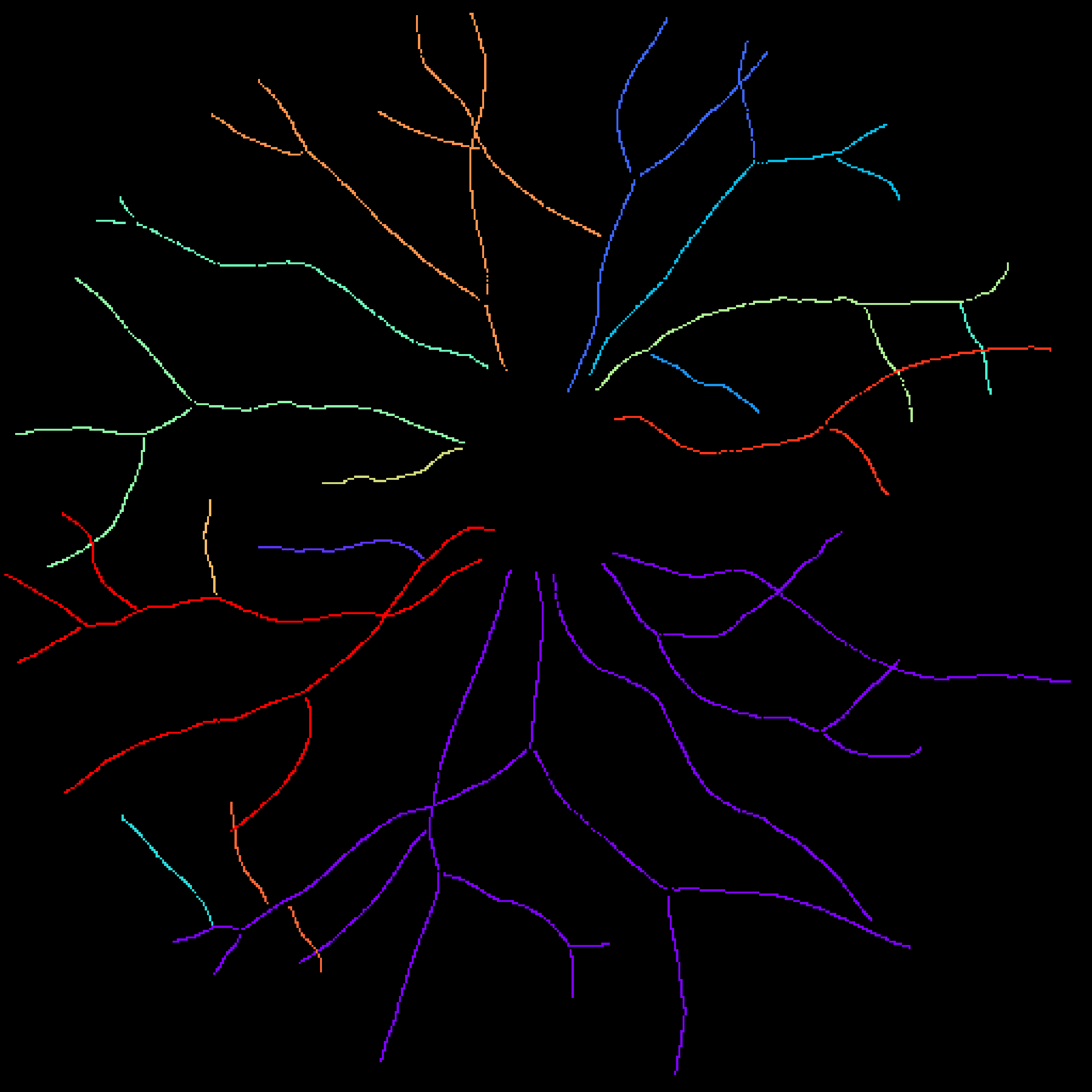}
    \end{subfigure}%
    \hspace*{\fill}%
    \caption{Visualization of the identified invariant (left) and data-driven (right) $\delta$-connected components on Fig.~\ref{fig:vesselness_example}.
    }\label{fig:qualitative}
\end{figure}
For a qualitative comparison, we first consider STAR 48 (cf.~Fig.~\ref{fig:vesselness_example} top-left).
Fig.~\ref{fig:qualitative} shows the components found using the invariant (left) and data-driven (right) $\delta$-connected components algorithm.
We see slight differences between both images, but conclude that the qualitative performance of the data-driven $\delta$-connected components is a bit better than the invariant $\delta$-connected components.

To objectively compare the performance of both methods, we define the relative error measure:
\begin{equation}\label{eq:accuracy}
E = 1-\frac{\#\text{ pixels of components covering more than one GT vessel tree}}{\#\text{ pixels of all components}}.
\end{equation}
We apply this error measure to all eight optic disc centered images of the STAR dataset \cite{AbbasiSureshjani2015biologicallyInspired,Zhang2016robust}, and plot the results in the scatterplot in Fig.~\ref{fig:accuracies}.
In the green region the data-driven $\delta$-connected components outperform the invariant ones, and in the red area vice versa.
Although a single run of the connected component algorithm for the full vascular tree does not provide a flawless vascular tree classification (Fig.~\ref{fig:qualitative}), 
we see in Fig.~\ref{fig:accuracies} that for the majority of the images, the data-driven $\delta$-connected components perform better.

The experimental results support the advantage of incorporating the underlying data to guide movement along the vascular structures using a cost function.
However, the cost function also leads to higher computation costs, as a smaller time step is required to maintain stability when solving the dilation PDE.
\subsubsection*{Conclusion.}\label{sec:conclusion}
We presented a new algorithm to efficiently identify data-driven $\delta$-connected components.
It indeed finds all connected components, as we proved in Thm.~\ref{thm:monotonicity_connected_components}.
We also motivated (Thm.\ref{thm:K_lower_bound}) that previous data-driven Riemannian metrics methods algorithms \cite{Pai2025EntropicGroup} are not accurate enough for our purposes.
The experimental results support that including the underlying data (via a cost function) improves the found components, and that data-driven $\delta$-connected components outperform invariant $\delta$-connected components (where $C = 1$).
\\
\noindent
\textbf{Future work.}
Accurate identification of full vascular trees in a single connected component algorithm remains challenging due to complex situations (crossings near bifurcations, kissing vessels, etc.).
Promising methods for significant point identification presented in \cite{Morales2017retinal} can be helpful, possibly with extensions to the lifted space $\M_2$. 
Alternatively, we could identify the $\delta$-connected components using a low $\delta$ to find all sub-components, connecting them with a decision tree.


\ifcameraready
\subsubsection{Acknowledgements.}
We gratefully acknowledge the Eindhoven AI Institute (EAISI) for its financial support through the \href{https://www.tue.nl/en/research/institutes/eindhoven-artificial-intelligence-systems-institute/ai-research/eaisi-emdair-program/#c392690}{EMDAIR programme}. 
The Dutch Research Council (NWO) is furthermore gratefully
acknowledged for financial support via \href{VIC.202.031}{nwo.nl/en/projects/vic202031}.
\fi

\bibliographystyle{splncs04}
\bibliography{references}
\end{document}